\documentclass[11pt,a4paper,reqno]{amsart}
\usepackage[T1]{fontenc}
\usepackage{lmodern}
\usepackage[width=154mm,height=238mm,hcentering,headsep=6mm,headheight=14pt]{geometry}
\usepackage{amsmath,amssymb,booktabs}
\usepackage[expansion=false]{microtype}
\usepackage[unicode,hidelinks]{hyperref}
\hypersetup{
  pdftitle={A cyclotomic class number criterion for x\textasciicircum p + (x+1)\textasciicircum p = Y\textasciicircum q},
  pdfauthor={Ingo Althöfer, Karsten Müller, Ákos Pintér},
  pdfsubject={Sums of consecutive powers and relative class numbers}}
\allowdisplaybreaks[1]
\newtheorem{theorem}{Theorem}[section]
\newtheorem{proposition}[theorem]{Proposition}
\newtheorem{lemma}[theorem]{Lemma}
\newtheorem{corollary}[theorem]{Corollary}
\theoremstyle{remark}
\newtheorem{example}[theorem]{Example}
\numberwithin{equation}{section}
\newcommand{\Z}{\mathbb Z}
\newcommand{\Q}{\mathbb Q}
\newcommand{\F}{\mathbb F}
\newcommand{\OO}{\mathcal O}
\newcommand{\pp}{\mathfrak p}
\newcommand{\aaI}{\mathfrak a}
\newcommand{\bbI}{\mathfrak b}
\newcommand{\II}{\mathfrak I}
\newcommand{\ffI}{\mathfrak f}
\newcommand{\DD}{\mathfrak D}
\newcommand{\PP}{\mathfrak P}
\newcommand{\TT}{\mathcal T}
\newcommand{\conj}[1]{\overline{#1}}
\DeclareMathOperator{\Cl}{Cl}
\DeclareMathOperator{\ord}{ord}
\DeclareMathOperator{\Tr}{Tr}
\DeclareMathOperator{\Res}{Res}
\newcommand{\arxivref}[1]{\href{https://arxiv.org/abs/#1}{arXiv:#1}}

\begin{document}
\title[A cyclotomic class number criterion]{A cyclotomic class number criterion for
  $x^p+(x+1)^p=Y^q$}
\author[I. Althöfer]{Ingo Althöfer}
\author[K. Müller]{Karsten Müller}
\author[Á. Pintér]{Ákos Pintér}
\date{26 December 2026}

\begin{abstract}
Let \(p\ge5\) and \(q\) be distinct odd primes. A positive integer solution
of \mbox{\(x^p+(x+1)^p=Y^q\)} determines an ideal class in the minus part of the
class group of the \(p\)th cyclotomic field. We prove that this class has
order \(q\) if \(q>p\) or if \(p\mid 2x+1\). In particular, in either case
\(q\) divides the relative class number. The proof uses a trace in the maximal
real subfield and a lifted Frobenius congruence. For \(5\le p\le101\) we use
Jacobi sums to test the possible nontrivial classes. A rational approximation
and a sieve at primes of residue degree two then show that \(x^p+(x+1)^p\)
is never a perfect power for \(x\ge1\) and any prime \(p\) in this range.
\end{abstract}
\maketitle

\section{Introduction}

We consider
\begin{equation}\label{general}
 x^p+(x+1)^p=y^n,\qquad x,y\in\Z_{>0},\quad n\in\Z_{\ge2},
\end{equation}
where \(p\ge5\) is prime. We first state the application of our method.

\begin{theorem}\label{thm:finite}
Equation \eqref{general} has no solution for any prime \(5\le p\le101\).
\end{theorem}

For a prime divisor \(q\) of \(n\), put \(Y=y^{n/q}\). Then
\begin{equation}\label{primeeq}
 x^p+(x+1)^p=Y^q,\qquad x,Y\in\Z_{>0}.
\end{equation}
Write \(\zeta=\exp(2\pi i/p)\), \(K=\Q(\zeta)\) and
\(K^+=\Q(\zeta+\zeta^{-1})\). Write \(h_p^-=h(K)/h(K^+)\) for the relative
class number and \(\Cl(K)^-[q]\) for the subgroup of classes killed by
\(q\) on which complex conjugation acts by inversion.

\begin{theorem}[Class number criterion]\label{thm:criterion}
Let \(p\ge5\) and \(q\) be distinct odd primes. To any positive solution of
\eqref{primeeq} we associate a class \([\II]\in\Cl(K)^-[q]\) in
\eqref{quotient}. If
\[
             q>p \qquad\text{or}\qquad p\mid 2x+1 ,
\]
then \([\II]\) has exact order \(q\). In particular, \(q\mid h_p^-\).
\end{theorem}

The second condition also applies when \(q<p\). In
Section~\ref{sec:hand} we obtain the same conclusion for \(p=2q+1\).
These criteria require no class number computations.
For comparison, Bugeaud and Hanrot
\cite{BH} proved that a solution of \(X^p-1=Y^q\) in nonzero integers
with odd primes \(q>p\) implies \(q\mid h_p^-\)
\cite[Theorem~6.1]{Bilu}. In that equation one summand is fixed.
Here the bases differ by one. This suggests dividing the cyclotomic
factor by \(1+\zeta\), since
\[
 \alpha=\frac{x+(x+1)\zeta}{1+\zeta}
 \quad\text{satisfies}\quad
 \alpha-\conj\alpha=\frac{\zeta-1}{\zeta+1}
\]
independently of \(x\).

\subsection*{Method}
Put \(t=2x+1\) and \(d=\gcd(t,p)\). We have \(dt=u^q\) for an odd
integer \(u>1\). If \(\II\) is principal, then
\(\alpha/\conj\alpha=z^q\) with \(z\conj z=1\). A trace argument forces
\(d=1\), and lifting Frobenius at a prime dividing \(u\) gives \(u\ge q\).
The product of the distances from \(1\) of the conjugates of \(z\), one
from each conjugate pair, contradicts this lower bound when \(q>p\).

For \(5\le p\le101\) there are just 25 pairs of distinct primes \(p,q\)
with \(q\ge5\) and \(q\mid h_p^-\). For each pair we construct generators
of the relevant part of the class group by Jacobi sums and use one split
prime to show that \([\II]=1\). It remains to treat \(5\le q<p\le101\).
The same product of distances bounds \(u\), except when the exponent of
\(u\) in the estimate vanishes. In this case a truncation of a rational
power series supplies the bound. Finally, suitable primes \(\ell\) of
residue degree two force \(\ell\mid(u-1)u(u+1)\). Their product alone
suffices to contradict the bound.

\subsection*{Related results}
For \(q=2,3\) we use the main theorem of Darmon and Merel
\cite{DM}, together with modularity \cite[Theorem~A]{BCDT} for \(q=3\).
Fermat's last theorem treats \(q=p\). For \(q\ge3\), Beal's conjecture
would rule out \eqref{primeeq} since \(\gcd(x,x+1)=1\). OpenAI has
announced a proof and released a separate formal proof in Lean
\cite{Beal}. Our arguments are independent of both. The proof of
Theorem~\ref{thm:finite} uses classical theorems and explicit finite
calculations. We give the verification programs as ancillary files.

For each fixed \(p\ge7\), effective finiteness follows from Hajdu and
Herendi \cite[Theorem~2.2]{HH}, applied to \(G_{p+1}(X)=(X+1)^p+X^p\).
Pintér \cite{Pinter} gave exponent bounds for \(x^k+(x+1)^k=y^n\).
For \(k=5\) and \(n\ge3\) he restricted \(n\) to the 34 primes from
23 to 181 and bounded the number of positive triples by 104.
For \(k\equiv2\pmod4\), \(k\ge6\), Koutsianas and Tzanakis
\cite[Theorems~1.1 and~1.3]{KT} excluded positive solutions with
\(n\ge3\) when \(k\le100\) or every odd prime divisor of \(k\) is
\(3\bmod4\).

For general coprime bases, Dahmen and Siksek \cite{DS} excluded the
signatures \((5,5,7)\), \((5,5,19)\) and \((7,7,5)\). For \(p=7,11\),
results of Billerey, Chen, Dieulefait and Freitas \cite{BCDF1,BCDF2}
cover in particular \(p\mid 2x+1\). The second equation in
\eqref{uv} below, with \(v>1\), is a special case of the strong
Fermat--Catalan equation
\((a^p+b^p)/(a+b)=p^e v^q\), \(e\in\{0,1\}\).
We do not use the nonexistence assertion proposed in
\cite[Theorem~1]{Mihailescu}.

\section{The quotient of two conjugate factors}\label{sec:ideal}

Set \(m=(p-1)/2\), \(t=2x+1\), \(d=\gcd(t,p)=p^e\), and
\[
 P(X)=\sum_{i=0}^m\binom p{2i}X^i,\qquad
 F=\frac{x^p+(x+1)^p}{t}
   =\left(\frac t2\right)^{2m}P(t^{-2}).
\]
The two integers \(t,F\) are odd, and \(2^{2m}F\equiv p\pmod t\).
If \(p\mid t\), then \(2^{2m}F\equiv p\pmod{p^2}\).
Otherwise \(2^{2m}F\equiv t^{p-1}\not\equiv0\pmod p\).
Thus \(dt\) and \(F/d\) are coprime and their product is \(Y^q\). We get
\begin{equation}\label{uv}
 dt=u^q,\qquad F=dv^q,\qquad (u,v)=1,\qquad (p,u)=d,\qquad p\nmid v .
\end{equation}
This is the prime case of the factorization in \cite[Lemma~3.1]{Pinter}.
Here \(u\ge3\) is odd and \(v>1\), since
\(F\ge(1+2^p)/3>p\). As \(1<P(t^{-2})<P(1)=2^{2m}\),
\begin{equation}\label{vsize}
 \sqrt v=2^{-m/q}d^{-p/(2q)}u^mP(t^{-2})^{1/(2q)}<u^m .
\end{equation}

Assume henceforth, except where stated otherwise, that \(q\) is odd and
\(q\ne p\). Write \(\OO=\Z[\zeta]\), \(\sigma_j(\zeta)=\zeta^j\) for
\(p\nmid j\), and \(N\) for the absolute norm in \(K\). Put
\[
 \eta=\frac{\zeta-1}{\zeta+1},\qquad
 \alpha=\frac{t+\eta}{2},\qquad
 \gamma=\frac{\alpha}{\eta^e},\qquad \pp=(\eta).
\]
Then \(\conj\eta=-\eta\), \(N(1+\zeta)=1\), \(N(\eta)=p\) and
\((p)=\pp^{p-1}\). The product of the conjugates of \(\alpha\) is \(F\).
Hence \(\ord_\pp\alpha=e\), so \(\gamma\) is integral and prime to \(\pp\).
For \(1\le i<j<p\) we have
\[
 N\bigl(\sigma_i(\alpha)-\sigma_j(\alpha)\bigr)
       =N\left(\frac{\zeta^i-\zeta^j}{(1+\zeta^i)(1+\zeta^j)}\right)=p .
\]
This proves that the conjugates of \((\gamma)\) are
pairwise coprime. Their product is \((v)^q\), so
\((\gamma)=\aaI^q\) for an integral ideal \(\aaI\) of norm \(v\).
Set \(\bbI=\conj{\aaI}\). Then \((\aaI,\bbI)=1\), and
\begin{equation}\label{quotient}
 W=\frac{\alpha}{\conj\alpha}=\frac{t+\eta}{t-\eta}
   =(-1)^e\frac{\gamma}{\conj\gamma},\qquad
 \II=\aaI/\bbI,\qquad (W)=\II^q,\qquad [\II]\in\Cl(K)^-[q].
\end{equation}

Write \(D_q\) for the minus part of the \(q\)-primary class group of \(K\).
Its order is \(q^{\ord_q h_p^-}\). Indeed, the \(q\)-primary group is the
direct product of its plus and minus parts since \(q\) is odd. Extension of
ideals from \(K^+\) is injective on its \(q\)-primary group, as norm after
extension is squaring. Conversely, for a plus class \(C\), extension after
norm gives \(C\conj C=C^2\). Thus every plus class of \(q\)-power order
comes from \(K^+\).

\begin{lemma}\label{lem:unit}
Suppose \(B\in K^\times\), \(B\conj B=1\) and \((B)=\mathfrak c^q\).
Then \(B\in K^{\times q}\) if and only if \(\mathfrak c\) is principal.
\end{lemma}
\begin{proof}
One implication follows by unique factorization of ideals. If
\(\mathfrak c=(b)\), then \(B^2/(b/\conj b)^q\) is a unit with all
conjugates of absolute value one. By Kronecker's theorem it lies in
\(\mu_{2p}\), on which raising to \(q\) is bijective. Thus \(B^2\),
and hence \(B\), is a \(q\)th power.
\end{proof}

\begin{lemma}\label{lem:quotient}
If \([\II]=1\), there exists \(z\in K^\times\) such that
\begin{equation}\label{z}
 z^q=\frac{t+\eta}{t-\eta},\qquad z\conj z=1,\qquad (z)=\aaI/\bbI .
\end{equation}
The ideals \(\DD_\pm=(z\pm1)\bbI\) are integral and satisfy
\begin{equation}\label{D}
 \DD_-=\pp^{1-e},\qquad
 \ord_\pp\DD_+=(p-1)\ord_p t-1\quad\text{if }e=1.
\end{equation}
\end{lemma}
\begin{proof}
Apply Lemma~\ref{lem:unit} to \(W\). The norm \(z\conj z\) is positive
and its \(q\)th power is one. Equality of ideals follows from \((z)^q=\II^q\).
Since \(z\bbI=\aaI\), both \(\DD_\pm\) are integral. The cofactor ideals
\[
 \left(\frac{z^q\pm1}{z\pm1}\right)\bbI^{q-1}
\]
are integral by the geometric sum formula. Multiplying them by
\(\DD_\pm\) gives \(((z^q\pm1)\conj\gamma)\). For the two signs we have
\[
 (z^q-1)\conj\gamma=(-1)^e\eta^{1-e},\qquad
 (z^q+1)\conj\gamma=(-1)^e t/\eta^e .
\]
At \(\pp\), \(z\) is a unit and conjugation acts trivially on the residue
field. Hence \(z^2\equiv1\) and \(z\equiv z^q\equiv(-1)^e\pmod\pp\),
using \(t/\eta\equiv0\) when \(e=1\). For \(e=0\) this gives
\(\pp\mid\DD_-\), proving the first equality in both cases.
For \(e=1\) the plus cofactor polynomial reduces to \(q\ne0\bmod p\).
This gives the second equality.
\end{proof}

\section{Trace, Frobenius and the class number criterion}\label{sec:trace}

Assume \([\II]=1\) and choose \(z\) as in Lemma~\ref{lem:quotient}.
For \(1\le j\le m\), put
\[
 c_j=\tan(\pi j/p),\qquad s_j=\arctan(c_j/t),\qquad
 z_j=\sigma_j(z),\qquad a_j=|z_j-1|.
\]
We have \(3/p<c_j<p\), by the bounds for \(\tan(\pi/p)\) and
\(\cot(\pi/(2p))\). Since \(\sigma_j(\eta)=ic_j\), equation \eqref{z}
gives unique integers \(0\le h_j<q\) such that
\begin{equation}\label{angles}
 z_j=\exp(2i\theta_j),\qquad \theta_j=\frac{\pi h_j+s_j}{q},\qquad
 a_j=2\sin\theta_j .
\end{equation}
Let \(k\) be the number of indices with \(h_j=0\). Taking norms of
\(\DD_-\) in \eqref{D} and pairing conjugate embeddings gives
\begin{equation}\label{prod}
                   \sqrt v\prod_{j=1}^m a_j=\sqrt{p/d}.
\end{equation}

\begin{lemma}[Trace]\label{lem:trace}
If \([\II]=1\), then \(d=1\).
\end{lemma}
\begin{proof}
Suppose \(d=p\) and set \(h=\ord_p t=q\ord_p u-1\ge q-1\).
Both factors of
\[
                        X=\eta\,\frac{z+1}{z-1}
\]
change sign under conjugation, so \(X\in K^+\). Since \(\DD_-=(1)\),
\eqref{D} gives
\[
                   (X)=\pp\DD_+,\qquad \ord_\pp X=(p-1)h .
\]
Thus \(X/p^h\) is an algebraic integer in \(K^+\).

The \(m\) real conjugates of \(X\) are \(X_j=c_j\cot\theta_j\).
If \(h_j=0\), strict convexity gives
\(\tan(s_j/q)<\tan(s_j)/q\). Also
\(\cot(s_j/q)<q/s_j<q/\sin s_j\). Therefore
\[
                 qt<X_j<q\sqrt{t^2+c_j^2}.
\]
If \(h_j\ne0\), the distance of \(\theta_j\) from \(\{0,\pi\}\) exceeds
\(\pi/(2q)\), so \(|X_j|<qc_j\). No \(X_j\) vanishes, since \(z=-1\)
would imply \(t=0\). It follows that
\begin{equation}\label{trace}
 0<\Tr_{K^+/\Q}(X^2)-kq^2t^2
       < q^2\sum_{j=1}^m c_j^2 < q^2mp^2 < p^{2(q-1)} .
\end{equation}
The last comparison holds at \(q=3\) since \(9m<p^2\), and the ratio
\(p^{2(q-1)}/q^2\) increases with \(q\). But the difference in
\eqref{trace} is an integer divisible by \(p^{2h}\), a contradiction.
\end{proof}

\begin{lemma}[Lifting Frobenius]\label{lem:frob}
If \([\II]=1\), then \(u\ge q\).
\end{lemma}
\begin{proof}
Suppose \(u<q\). By Lemma~\ref{lem:trace}, \(t=u^q\) and \(p\nmid u\).
Choose a prime \(r\mid u\) and put \(h=\ord_r u\). In
\(\OO\otimes_\Z\Z_{(r)}\) both \(z\) and \(\eta\) are units, since
\(r\nmid pv\). We have
\[
 z^q\equiv-1\pmod{r^{qh}},\qquad
 \sigma_r(z)\equiv z^r\pmod r .
\]
The second congruence is the Frobenius identity modulo \(r\).
Since \(r\) is odd, the \(q\)th powers of \(\sigma_r(z)\) and \(z^r\)
are both \(-1\) modulo \(r^{qh}\). In the difference of these powers
the cofactor of \(\sigma_r(z)-z^r\) reduces to \(q(z^r)^{q-1}\) modulo
\(r\). It is a unit at every prime above \(r\), as \(r<q\). Hence
\[
                     \sigma_r(z)\equiv z^r\pmod{r^{qh}} .
\]

Clearing denominators gives the integral ideal
\[
              \mathfrak C=(\sigma_r(z)-z^r)\,\sigma_r(\bbI)\bbI^r .
\]
It is nonzero. Iterating \(\sigma_r(z)=z^r\) would make \(z\) a root
of unity, contrary to \((z)=\aaI/\bbI\) with \(\aaI,\bbI\) coprime of
norm \(v>1\). Since \((r)^{qh}\mid\mathfrak C\) and all conjugates of
\(z\) have absolute value one, we have
\[
 r^{2mqh}\le N(\mathfrak C)\le 2^{2m}v^{r+1}.
\]
Using \eqref{vsize}, we obtain \(r^q<2u^{r+1}\).

On the other hand, \(q\ge u+2\), and
\((u+2)\log r-(r+1)\log u\) is concave in \(r\) on \([3,u]\).
At \(r=u\) its value is \(\log u>\log2\). At \(r=3\) use
\(3^{u+2}>2u^4\), which holds for \(u=3,5\) and persists because
\(3^{u+2}/u^4\) increases for \(u\ge5\). This is a contradiction.
\end{proof}

\begin{lemma}[Product estimate]\label{lem:size}
If \([\II]=1\), \(q\ge5\) and \(t\ge10p\), then
\begin{equation}\label{size}
 2^{-m/q}p^{-k}(5/q)^m u^{m-qk}
       <\sqrt p<
 2^m(p/q)^k u^{m-qk}.
\end{equation}
\end{lemma}
\begin{proof}
For \(h_j=0\), concavity of sine and \(s_j<c_j/t\) give
\[
 \frac5{pq}<\frac{2c_j}{q\sqrt{1+c_j^2/t^2}}
       \le t a_j=2t\sin(s_j/q)<\frac{2p}{q}.
\]
For \(h_j\ne0\), since \(s_j<1/10<\pi/6\), we have
\(\min(\theta_j,\pi-\theta_j)>5\pi/(6q)\). Concavity on
\([0,\pi/6]\) gives \(a_j>2\sin(5\pi/(6q))\ge5/q\), and \(a_j\le2\).
Use \(d=1\), \(t=u^q\) and \(2^{-m/q}u^m<\sqrt v<u^m\) in
\eqref{prod}.
\end{proof}

\begin{proof}[Proof of Theorem~\ref{thm:criterion}]
Assume \([\II]=1\). By Lemmas~\ref{lem:trace} and~\ref{lem:frob},
\(p\nmid t\) and \(u\ge q\). Suppose now \(q>p\). Then
\(t=u^q\ge q^q>10p\). If \(k=0\), \eqref{size} gives
\(\sqrt p>5^m/2>\sqrt{2m+1}\). If \(k\ge1\), it gives
\(\sqrt p<2^m q^{m-q}<1\), since \(q\ge2m+3\). Both are impossible.
Thus under either hypothesis the class is nontrivial. Its order is \(q\)
by \eqref{quotient}, and \(q\mid h_p^-\) by the order of \(D_q\).
\end{proof}

\section{The exceptional ideal classes}\label{sec:jacobi}

\begin{proposition}\label{prop:principal}
For distinct primes \(5\le p\le101\) and \(q\ge5\), every positive
solution of \eqref{primeeq} has \([\II]=1\).
\end{proposition}

Write \(\nu=\ord_q h_p^-\), so that \(|D_q|=q^\nu\). Only \(\nu>0\)
requires a test. We first give the algebraic justification and then the
finite computations.

\subsection{Representatives for the torsion classes}
Suppose that \(\beta_s\in K^\times\) and fractional ideals \(\ffI_s\),
\(1\le s\le r\), satisfy
\begin{equation}\label{betas}
 \beta_s\conj{\beta_s}=1,\qquad
 (\beta_s)=\ffI_s^{q^{f_s}},\qquad f_s\ge1,\qquad
 \sum_{s=1}^r f_s=\nu .
\end{equation}
If the \(\beta_s\) are independent in \(K^\times/K^{\times q}\), then
\[
                   C_s=[\ffI_s]^{q^{f_s-1}},\quad 1\le s\le r,
\]
form a basis of \(D_q[q]\). Indeed, \(\ffI_s\conj{\ffI_s}=(1)\)
by unique factorization of ideals, so \([\ffI_s]\in D_q\).
A relation \(\prod_s C_s^{n_s}=1\) would make
\(\prod_s\ffI_s^{n_s q^{f_s-1}}\) principal. Lemma~\ref{lem:unit} would
then give \(\prod_s\beta_s^{n_s}\in K^{\times q}\).
Consequently the homomorphism
\[
          \bigoplus_s\Z/q^{f_s}\Z\longrightarrow D_q,\qquad
                    e_s\longmapsto[\ffI_s]
\]
is injective on its \(q\)-torsion. Any nontrivial kernel would contain an
element of order \(q\). Thus the map is injective, and it is an isomorphism
by \eqref{betas}. Writing \([\II]=\prod_s C_s^{n_s}\) and applying
Lemma~\ref{lem:unit} again gives
\begin{equation}\label{classes}
                      W\prod_s\beta_s^{-n_s}\in K^{\times q}.
\end{equation}

\subsection{Construction by Jacobi sums}
Let \(g\) generate \(\F_p^\times\). Write \([a]_p\) for the least
positive representative of a nonzero residue and \(A_i=[g^i]_p\).
Choose a prime \(L\equiv1\pmod p\) and a primitive root \(b\) modulo \(L\).
Let \(\chi\) be the character of \(\F_L^\times\) with \(\chi(b)=\zeta\),
extended by zero. Define
\[
 J_h=\sum_{x\in\F_L}\chi(x)\chi^h(1-x),\qquad
 J=\prod_{h=1}^{p-2}J_h,\qquad R_0=J/\conj J .
\]
As \(\chi,\chi^h,\chi^{h+1}\) are nontrivial, the Gauss sum identity for
Jacobi sums gives \(J_h\conj{J_h}=L\). To recall the argument, for the
additive character \(e_L(x)=\exp(2\pi i x/L)\) put
\(\tau(\psi)=\sum_x\psi(x)e_L(x)\). Grouping the terms of
\(\tau(\chi)\tau(\chi^h)\) by the sum of their arguments gives
\(J_h\tau(\chi^{h+1})\), the group with sum zero contributing zero.
For nontrivial \(\psi\),
\(
 |\tau(\psi)|^2=\sum_{a\ne0}\psi(a)\sum_{y\ne0}e_L((a-1)y)=L
\),
as required.

At the prime \(\PP_a\) given by \(\zeta\mapsto b^{a(L-1)/p}\),
\(1\le a<p\), the reduction of \(J_h\) is
\[
                \sum_{x\in\F_L}x^{a(L-1)/p}(1-x)^{[ah]_p(L-1)/p}.
\]
It vanishes exactly when \(a+[ah]_p<p\). Equality is excluded by
\(h\ne p-1\). In the expansion only degree \(L-1\) can contribute,
and when present its coefficient is a signed binomial coefficient with
top index below \(L\), hence nonzero modulo \(L\). Since \(L\) splits
completely and \(J_h\conj{J_h}=L\), each valuation is zero or one and
there are no prime factors away from \(L\). As \([ah]_p\) runs through
all nonzero residues except \(p-a\), we get
\[
               \ord_{\PP_a}R_0=(p-1-a)-(a-1)=p-2a .
\]

Let \(V_{ji}=p-2A_{i+j}\) for \(0\le i,j<m\). For any integer column
\(v_s=(v_{is})_{0\le i<m}\) with \(Vv_s\equiv0\pmod{q^{f_s}}\), put
\begin{equation}\label{columns}
             \beta_s=\prod_{i=0}^{m-1}\sigma_{A_i}(R_0)^{v_{is}} .
\end{equation}
Indeed, \(\ord_{\PP_{A_j}}\sigma_{A_i}(R_0)=p-2A_{i+j}\), and the
other \(m\) valuations at \(L\) are their negatives. This proves the
first two assertions of \eqref{betas}.

\subsection{Reduction at a split prime}
Choose a prime \(\ell\ne L\) with \(\ell\equiv1\pmod{pq}\) and
\(Z\in\F_\ell^\times\) of order \(p\). For \(0\le j<m\) let
\(\rho_j\) denote reduction at \(\zeta\mapsto Z^{A_j}\), and put
\[
 H_j=\rho_j(\eta),\qquad
 \kappa=(\ell-1)/q,\qquad
 B_{js}=\rho_j(\beta_s)^\kappa\in\mu_q(\F_\ell).
\]
All \(\beta_s\) are units above \(\ell\). Thus a relation modulo \(q\)th
powers would give \(\prod_s B_{js}^{n_s}=1\) in every row.
To prove independence we check that for every nonzero
\((n_1,\ldots,n_r)\in\F_q^r\) this product differs from one in at least two rows.

By \eqref{uv} and \eqref{classes}, the residue of \(t\) belongs to
\[
           \TT_\ell=\{0\}\cup(\F_\ell^\times)^q
                          \cup p^{-1}(\F_\ell^\times)^q
\]
and satisfies
\begin{equation}\label{local}
 \left(\frac{t+H_j}{t-H_j}\right)^\kappa
      =\prod_s B_{js}^{n_s}\qquad(t\ne\pm H_j).
\end{equation}
Both cosets must be allowed here, since principality has yet to be proved.
The \(2m\) elements \(\pm H_j\) are distinct, so at most one row is omitted.
Our independence check still applies after any such omission.

\subsection{The finite checks}
\begin{proof}[Proof of Proposition~\ref{prop:principal}]
We use the relative class number formula
\cite[Theorem~4.17]{Washington} in the form
\begin{equation}\label{classno}
 h_p^-=
 \frac{\left|\Res\left(X^m+1,\ \sum_{i=0}^{m-1}(2A_i-p)X^i\right)\right|}
      {(2p)^{m-1}} .
\end{equation}
There are \(2p\) roots of unity in \(K\), and the Hasse unit index is one.
Indeed, for every unit \(\epsilon\), the quotient
\(\epsilon/\conj\epsilon\) is a root of unity congruent to one modulo
\(\pp\). Hence it belongs to \(\mu_p\) and equals \(\xi^2\) for some
\(\xi\in\mu_p\). Thus \(\epsilon/\xi\) is real. For an odd character
\(\psi\) modulo \(p\), pairing \(a\) with \(p-a\) in
\(\sum_{a=1}^{p-1}a\psi(a)\) gives the second polynomial in
\eqref{classno} evaluated at \(\psi(g)\). These values of \(\psi(g)\)
run through the roots of \(X^m+1\), and the factor \(2p\) cancels one
denominator in the product formula.

We compute the resultant as the determinant of multiplication by the
second polynomial modulo \(X^m+1\), using the power basis. Factoring the
resulting integers \(h_p^-\) gives exactly the pairs in
Table~\ref{tab:classes}. For each row we take the least positive
primitive roots \(g,b,w\) modulo \(p,L,\ell\), respectively, and
\(Z=w^{(\ell-1)/p}\) in \(\F_\ell\).

\begin{table}[tb]
\caption{All pairs with \(q\mid h_p^-\), \(5\le p\le101\), \(q\ge5\),
\(q\ne p\). The orders of the generating classes are \(q^{f_s}\).}
\label{tab:classes}
\centering\small
\setlength{\tabcolsep}{4.2pt}
\begin{tabular}{@{}rrrrl@{\hspace{1.8em}}rrrrl@{}}
\toprule
\(p\)&\(q\)&\(L\)&\(\ell\)&\(f_s\)&\(p\)&\(q\)&\(L\)&\(\ell\)&\(f_s\)\\
\cmidrule(r){1-5}\cmidrule(l){6-10}
41&11&83&2707&1,1     &79&5&1423&7901&1\\
43&211&173&36293&1    &79&53&317&75367&1\\
47&5&283&941&1        &79&377911&317&119419877&1\\
47&139&283&39199&1    &83&279405653&167&510194722379&1\\
53&4889&107&4145873&1 &89&113&179&60343&1\\
59&233&709&82483&1    &89&118401449&179&611188279739&1\\
61&41&367&5003&1      &97&577&389&1231319&1\\
61&1861&367&681127&1  &97&3457&389&14083819&1\\
67&12739&269&10242157&1&97&206209&389&80009093&1\\
71&7&569&6959&2       &101&5&607&5051&2,3\\
71&79241&569&56261111&1&101&601&607&121403&1\\
73&89&293&51977&1     &101&18701&607&18888011&1\\
73&134353&293&333464147&1&&&&&\\
\bottomrule
\end{tabular}
\end{table}

To obtain the columns \(v_s\) in \eqref{columns}, we diagonalize \(V\)
modulo \(q^{\nu+1}\). At each step we move an entry of least \(q\)-adic
valuation in the remaining block to the pivot position, breaking ties by
row and then column. We divide out its unit factor and clear the pivot
column and row by elementary operations. For each diagonal entry
\(q^{f_s}\) with \(f_s>0\), we take the corresponding column of the
accumulated column operations, reduced modulo \(q^{f_s}\). We check
\(Vv_s\equiv0\pmod{q^{f_s}}\) and \(\sum_s f_s=\nu\) directly.
We then evaluate the Jacobi sums modulo \(\ell\) by their definition.

For the 23 one-column cases put \(\omega=B_{01}\). We verify that
\(\omega\ne1\) and \(B_{j1}=\omega^{\lambda^j}\) for
\(\lambda\in\F_q^\times\). To find \(\lambda\) we compare the signed
shift \((-v_{m-1},v_0,\ldots,v_{m-2})\) of the column \(v\) with
\(\lambda v\) modulo \(q\). Each displayed equality for \(B_{j1}\) is
checked directly. Every row is nontrivial. Raising the left side of the
first available row of \eqref{local} to the inverse of \(\lambda^j\)
modulo \(q\) determines \(\omega^{n_1}\), which we test in the other rows.

For the two remaining pairs we enumerate all \(q^2\) coefficient vectors.
The minimum number of nonidentity coordinates for a nonzero vector is
15 at \((41,11)\) and 40 at \((101,5)\). In the latter case the classes
\([\ffI_1],[\ffI_2]\) have orders \(25,125\), respectively, while the
two \(C_s\) both have order 5.

The sum of \(|\TT_\ell|\) over the 25 pairs is \(55\,645\). In every
case the complete solution set of \eqref{local} for \(t\in\TT_\ell\) is
\[
            t\in\{0,1,-1\}\subset\F_\ell,\qquad
            (n_1,\ldots,n_r)=0\in\F_q^r .
\]
Thus \([\II]=1\). The program \texttt{jacobi.py} performs all these checks.
\end{proof}

\begin{example}\label{ex:41}
For \((p,q)=(41,11)\) we have \(h_{41}^-=121\). Take
\(L=83,\ \ell=2707,\ g=6,\ b=2,\ Z=632\). The two columns, transposed,
are
\[
\begin{array}{*{20}{r}}
 2&4&4&0&3&6&6&0&10&9&9&0&4&8&8&0&6&1&1&0\\
 10&0&2&4&4&0&3&6&6&0&10&9&9&0&4&8&8&0&6&1 .
\end{array}
\]
Write \(B_{js}=1085^{E_{js}}\) in \(\F_{2707}\). Even allowing all
\(t\bmod2707\), seven rows suffice. The last line counts surviving
triples \((t,n_1,n_2)\) after each row.
\[
\begin{array}{c|rrrrrrr}
 j&0&1&2&3&4&5&6\\ \hline
 H_j&1254&43&1872&1633&438&177&75\\
 E_{j1}&3&5&9&1&2&7&6\\
 E_{j2}&9&1&2&7&6&8&5\\
 \text{count}&29997&2747&267&31&5&5&3
\end{array}
\]
The determinants from rows \(0,1\) and \(2,3\) of \(E\) are
\(-42\) and \(61\), both nonzero modulo 11. Deleting any one row
therefore preserves rank two.
\end{example}

\section{An effective bound for the smaller exponents}\label{sec:bound}

Let \(5\le q<p\) and assume \([\II]=1\). For \(t\ge10p\), the
left side of \eqref{size} gives an upper bound for \(u\) if \(m-qk>0\),
and the right side does so if \(m-qk<0\). When \(m=qk\), neither side
depends on \(u\). In this case the leading power of \(t\) in \(F\) is a
\(q\)th power up to a constant, so a rational approximation is available.

\begin{lemma}\label{lem:series}
Suppose \(d=1\) and \(m=qr\) for some positive integer \(r\).
With \(B=2p^2\) and \(D=q^{r+1}(r+1)!\), one has
\begin{equation}\label{seriesbound}
                     t^2\le 2DB^{r+2}.
\end{equation}
\end{lemma}
\begin{proof}
Expand \(P(X)^{1/q}=\sum_{i\ge0}b_iX^i\) at zero with \(b_0=1\).
The binomial expansion in \(P(X)-1\) shows that \(Db_i\in\Z\) for
\(i\le r+1\), since the denominator of \(\binom{1/q}{s}\) divides
\(q^s s!\). We have \(r+1\le m<p\), so \(p\nmid D\).
Each nonconstant coefficient of \(P\) has valuation one at \(p\).
Thus all contributions to \(b_{r+1}\) from \((P-1)^s\) with \(s\ge2\)
vanish modulo \(p^2\), and
\[
               b_{r+1}\equiv q^{-1}\binom p{2r+2}
                        \not\equiv0\pmod{p^2}.
\]
In particular, \(|b_{r+1}|\ge1/D\). For \(i\ge1\), the bounds
\(\lvert\binom{1/q}{s}\rvert\le1\) and \(\binom p{2j}\le p^{2j}\)
give \(|b_i|\le2^{i-1}p^{2i}<B^i\), by counting the ordered compositions
of \(i\).

Suppose \(t^2>2DB^{r+2}\). The series converges absolutely at \(t^{-2}\)
and represents the positive root, since its \(q\)th power is \(P\) and
its coefficients are real. By \eqref{uv},
\[
 2^{2r}v=t^{2r}P(t^{-2})^{1/q}
     =\sum_{i=0}^r b_i t^{2(r-i)}+R .
\]
Geometric summation gives
\[
 |R|<\frac{2B^{r+1}}{t^2}<\frac1D,\qquad
 \left|R-\frac{b_{r+1}}{t^2}\right|
    <\frac{2B^{r+2}}{t^4}<\frac1{Dt^2}\le\frac{|b_{r+1}|}{t^2}.
\]
Hence \(DR\) is a nonzero integer of absolute value less than one.
\end{proof}

\begin{corollary}\label{cor:effective}
For fixed primes \(5\le q<p\), solutions of \eqref{primeeq} with
\([\II]=1\) have an effectively computable upper bound for \(u\).
\end{corollary}
\begin{proof}
By Lemma~\ref{lem:trace}, \(t=u^q\). If \(t<10p\), the conclusion is
immediate. Otherwise apply \eqref{size} for the finitely many
\(0\le k\le m\) with \(m\ne qk\), and Lemma~\ref{lem:series} in the
remaining case.
\end{proof}

For example, at \((p,q)=(83,41)\) we have \(m=q\).
Lemma~\ref{lem:series} contradicts \(t^2=u^{82}\ge41^{82}\) directly.

\section{A sieve using primes of residue degree two}\label{sec:sieve}

Throughout this section \(5\le q<p\le101\). For any solution we have
\([\II]=1\) by Proposition~\ref{prop:principal}. Thus \(d=1\),
\(u\ge q\), and \(t=u^q\ge5^5>10p\).

\begin{lemma}\label{lem:sieve}
Let \(\ell\equiv-1\pmod{pq}\) be prime and
\(G_\ell=\{w\in\F_{\ell^2}^\times:w^{\ell+1}=1\}\).
Choose \(w\in G_\ell\) of order \(p\) and put
\(H_j=(w^j-1)/(w^j+1)\), \(1\le j\le m\). Then
\begin{equation}\label{test}
           \frac{t+H_j}{t-H_j}\in G_\ell^q\qquad (1\le j\le m).
\end{equation}
If only \(t=0,\pm1\) satisfy these tests in \(\F_\ell\), then
\(\ell\mid(u-1)u(u+1)\).
\end{lemma}
\begin{proof}
Reduction at \(\zeta\mapsto w^j\) identifies conjugation with Frobenius.
In particular \(H_j^\ell=-H_j\ne0\), so neither \(t+H_j\) nor \(t-H_j\)
can vanish. By \eqref{z}, \(z\) is a unit at this prime and its reduction
belongs to \(G_\ell\), proving \eqref{test}. The \(q\)th power map on
\(\F_\ell\) is bijective since \((q,\ell-1)=1\). As \(t=u^q\), the three
residues \(0,\pm1\) for \(t\) give the same three residues for \(u\).
\end{proof}

\subsection{Computing the local sets}
All computations can be made in \(\F_\ell\). For \(A=w^j+w^{-j}\)
and \(s=v_0+v_0^{-1}\), where \(v_0=(t+H_j)/(t-H_j)\), one has
\begin{equation}\label{tracelocal}
 H_j^2=\frac{A-2}{A+2},\qquad
 t^2=H_j^2\,\frac{s+2}{s-2}.
\end{equation}
The denominators are nonzero since \(w^j\ne-1\) and \(v_0\ne1\).

Write \(S_i=g^i+g^{-i}\) for a generator \(g\) of \(G_\ell\).
To find \(T=S_1\) we try \(T=0,1,\ldots,\ell-1\) with \(T^2-4\)
nonsquare. The roots of \(X^2-TX+1\) then belong to \(G_\ell\).
Using \(S_0=2,\ S_{i+1}=TS_i-S_{i-1}\), we require
\(S_{(\ell+1)/r}\ne2\) for each prime \(r\mid\ell+1\).
This certifies order \(\ell+1\), since a trace of 2 means the element is 1.
For individual indices we also use the doubling identities
\(S_{2i}=S_i^2-2\) and \(S_{2i+1}=S_iS_{i+1}-T\).

Take \(w=g^{(\ell+1)/p}\) and put
\[
 \mathcal R_\ell=
 \left\{\frac{S_{iq}+2}{S_{iq}-2}:
                      1\le i\le\frac{\ell+1}{2q}\right\}.
\]
These indices give every nonidentity element of \(G_\ell^q\) up to
inversion, which preserves the trace. In \eqref{tracelocal} take
\(A=S_{j(\ell+1)/p}\). It suffices to check
\begin{equation}\label{intersection}
                    \bigcap_{j=1}^m H_j^2\mathcal R_\ell=\{0,1\}.
\end{equation}
Indeed, every admissible \(t^2\) belongs to this intersection.
The residues \(t=0,\pm1\) satisfy \eqref{test}, since \(-1\) and the
elements of order \(p\) are \(q\)th powers in \(G_\ell\).

\subsection{Multiplying the primes}
Let \(P_0\) be the product of any distinct primes satisfying the
congruence of Lemma~\ref{lem:sieve} and \eqref{intersection}, allowing
the empty product. Since \(u>1\), that lemma gives
\begin{equation}\label{lower}
           P_0\mid u^3-u,\qquad u^3\ge A_0:=\max(q^3,P_0).
\end{equation}
This step avoids enumerating combinations of residue classes.

For fixed \(u\) the expressions on the left and right of \eqref{size}
decrease as \(k\) increases. Their successive ratios are \(1/(pu^q)\)
and \(p/(qu^q)\), respectively, both less than one. Hence for \(m-qk>0\)
it suffices to contradict the lower estimate at \(k_-\), and for
\(m-qk<0\) the upper estimate at \(k_+\), where
\[
 k_-=\left\lfloor\frac{m-1}{q}\right\rfloor,\quad
 k_+=\left\lfloor\frac m q\right\rfloor+1,\quad
 a=m-qk_-,\quad b=qk_+-m.
\]
Substituting \(u\ge A_0^{1/3}\) and raising to the powers \(6q\) and \(6\),
respectively, we see that all \(k\) with \(m\ne qk\) are excluded if
\begin{align}
 (5^{3m}A_0^a)^{2q}
     &>q^{6qm}p^{6qk_-+3q}4^{3m},\label{lowercheck}\\
 (2^{3m}p^{3k_+})^2
     &<p^3(q^{3k_+}A_0^b)^2.\label{uppercheck}
\end{align}
If \(q\mid m\), we also require, with \(r=m/q\) and \(B,D\) as in
Lemma~\ref{lem:series},
\begin{equation}\label{rcheck}
                     A_0^{2q}>(2DB^{r+2})^3 .
\end{equation}
Indeed, \(t^6=u^{6q}\ge A_0^{2q}\), contrary to \eqref{seriesbound}.

\begin{proposition}\label{prop:small}
There is no positive solution of \eqref{primeeq} for primes
\(5\le q<p\le101\).
\end{proposition}
\begin{proof}
For each of the 276 pairs we start with \(P_0=1\) and perform
\eqref{lowercheck}, \eqref{uppercheck} and, when applicable, \eqref{rcheck}.
If these tests do not yet give a contradiction, we run through
\(\ell=2ipq-1\), \(1\le i\le188\), in order. For each prime encountered
we check \eqref{intersection}, multiply \(P_0\) by \(\ell\), and repeat
the comparisons. We stop as soon as all required inequalities hold.

The program \texttt{sieve.py} verifies that every prime used satisfies
\eqref{intersection} and that the comparisons succeed within this range
for every pair. Table~\ref{tab:sieve} gives the counts.
For 108 pairs \(P_0=1\) already suffices. The computation uses 784
distinct primes, counted 865 times over all pairs. The maximum is
26 primes at \((97,47)\), where the last prime is \(1\,714\,183\).
\end{proof}

\begin{table}[tb]
\caption{Counts for the sieve. For each \(p\), \(N\) counts the eligible
\(q\), \(N_0\) counts those needing no auxiliary prime, \(S\) is the
sum of the numbers of primes used, and \(M\) is their maximum per pair.}
\label{tab:sieve}
\centering\small
\begin{tabular}{@{}rrrrr@{\hspace{3em}}rrrrr@{}}
\toprule
\(p\)&\(N\)&\(N_0\)&\(S\)&\(M\)&\(p\)&\(N\)&\(N_0\)&\(S\)&\(M\)\\
\cmidrule(r){1-5}\cmidrule(l){6-10}
7&1&1&0&0&53&13&6&29&9\\
11&2&1&2&2&59&14&6&39&11\\
13&3&1&5&3&61&15&6&46&16\\
17&4&2&6&4&67&16&6&46&10\\
19&5&2&8&4&71&17&6&53&15\\
23&6&3&9&5&73&18&7&67&13\\
29&7&2&19&7&79&19&7&71&17\\
31&8&3&17&6&83&20&8&69&14\\
37&9&3&23&9&89&21&8&88&25\\
41&10&3&30&10&97&22&8&99&26\\
43&11&4&30&8&101&23&9&80&16\\
\cmidrule(l){6-10}
47&12&6&29&10&\text{All}&276&108&865&26\\
\bottomrule
\end{tabular}
\end{table}

\begin{example}\label{ex:11}
For \((p,q)=(11,5)\) the two primes used are 109 and 439. Their generator
traces \(T\) are 6 and 4, respectively. As \(j\) runs from 1 to 5, the
successive intersection sizes in \eqref{intersection} are
\[
                  11,3,2,2,2\qquad\text{and}\qquad44,11,5,2,2 .
\]
Thus \(u^3\ge109\cdot439=47\,851>36^3\). Already
\(t^2=u^{10}>36^{10}>100\cdot242^3\), contradicting
Lemma~\ref{lem:series}.
\end{example}

\begin{proof}[Proof of Theorem~\ref{thm:finite}]
Choose a prime \(q\mid n\) and put \(Y=y^{n/q}\). The triple
\((x,x+1,Y)\) is primitive and \(x(x+1)Y>1\). For \(q=2,3\) apply
parts (2) and (3) of the main theorem of Darmon and Merel \cite{DM},
using \cite[Theorem~A]{BCDT} for \(q=3\). The case \(q=p\) is
Fermat's last theorem. For \(q>p\), Proposition~\ref{prop:principal}
contradicts Theorem~\ref{thm:criterion}. Proposition~\ref{prop:small}
covers the remaining primes.
\end{proof}

\section{Small primes without a computer search}\label{sec:hand}

We give a direct comparison between consecutive powers when \(p=2q+1\).
It applies in particular to \((7,3)\), \((11,5)\) and \((83,41)\).

\begin{lemma}\label{lem:safe}
If \(q\ge3\) is prime and \(p=2q+1\) is prime, then for every positive
solution of \eqref{primeeq} the class \([\II]\) has order \(q\).
In particular \(q\mid h_p^-\).
\end{lemma}
\begin{proof}
Suppose \([\II]=1\). By Lemmas~\ref{lem:trace} and~\ref{lem:frob},
\(d=1\) and \(T=t^2=u^{2q}\ge q^{2q}>2qp^2\). The last inequality
follows from \(q^{2q-1}\ge q^5>2(2q+1)^2\) for \(q\ge3\). Now
\[
 (4v)^q=\sum_{i=0}^q\binom p{2i}T^{q-i},\qquad
 \frac{\binom p{2i}}{\binom qi}
     =\prod_{j=0}^{i-1}\frac{p-2j}{2j+1}.
\]
The ratio equals \(p\) at \(i=1\) and is less than \(p^i\) at \(i\ge2\),
so \((4v)^q<(T+p)^q\). In the expansion of \((T+p-1)^q\) the terms
beyond the first two have sum at most
\[
 T^q\sum_{i=2}^{\infty}(qp/T)^i
          <2(qp)^2T^{q-2}<qT^{q-1}.
\]
Hence \((T+p-1)^q<T^q+qpT^{q-1}\le(4v)^q\), a contradiction.
Now \eqref{quotient} gives exact order \(q\), as claimed.
\end{proof}

For \(p=5,7,11\) take \(g=2,3,2\), respectively. The determinants
in \eqref{classno} have orders \(2,3,5\) and values
\(10,-196,-234256\), giving \(h_p^-=1\) in each case.
Thus \([\II]=1\) for every odd \(q\ne p\), and
Theorem~\ref{thm:criterion} excludes \(q>p\). For \(q<p\), \(q\ge5\),
Lemma~\ref{lem:safe} handles \((11,5)\). Only \((7,5)\) and
\((11,7)\) remain. In both cases \(m=q-2\), \(u\ge q\) and
\(t=u^q\ge5^5>10p\). If \(k=0\),
\eqref{size} gives \(\sqrt p>5^m/2\), and if \(k\ge1\) it gives
\(\sqrt p<2^mp/q^3\le352/343\), both impossible. The cases
\(q=2,3,p\) follow as in the proof of Theorem~\ref{thm:finite}.

\subsection*{Seventh powers}
For \(p=7\) there is also a short direct proof that \(h(K)=1\).
Write \(w=\sum_{i=0}^6 b_i\zeta^i\in K\) with rational \(b_i\).
Round \(b_i+s\) to the nearest integer \(n_i\) and write
\(e_i=b_i+s-n_i\). As \(s\) ranges over \([0,1]\), the mean of
\(\sum_i e_i^2\) is \(7/12\). Choose \(s\) attaining at most this mean.
For \(w_0=w-\sum_i n_i\zeta^i\), we have
\(\sigma_j(w_0)=\sum_i e_i\zeta^{ij}\) for \(1\le j\le6\), since
the common shift cancels. Orthogonality gives
\[
 \sum_{j=1}^6|\sigma_j(w_0)|^2
     =7\sum_i e_i^2-\left(\sum_i e_i\right)^2\le49/12 .
\]
The arithmetic--geometric mean inequality yields
\(N(w_0)\le(49/72)^3<1\). Applying this to a quotient proves that
\(\OO\) is norm-Euclidean, hence principal.

For \(p=7\) one may also dispense with Darmon--Merel.
Lemma~\ref{lem:safe} treats cubes. For squares, \eqref{uv} still applies.
If \(d=7\), then \(t=7(u/7)^2\equiv7\pmod8\), giving \(x\equiv3\pmod4\)
and \(Y^2\equiv3\pmod4\). If \(d=1\), put \(t=u^2\). Then
\[
 64v^2=t^6+21t^4+35t^2+7,\qquad
 (16v)^2=(2t^3+21t)^2-301t^2+28 .
\]
For \(t\ge81\) the latter lies strictly between the squares of
\(2t^3+21t-1\) and \(2t^3+21t\), since
\(4t^3-301t^2+42t+27>0\). Below 81, \(t=49\) is excluded by
\(7\nmid u\). At \(t=9,25\) the expression for \(64v^2\) is
\(8,2\bmod11\), respectively, both nonsquares.

\section*{Computational material}
The ancillary files include \texttt{jacobi.py} and \texttt{sieve.py}
and their complete reference outputs. Both programs use exact integer
arithmetic and only the standard library of Python 3.9 or later.
From the directory containing the files, run \texttt{python3 run.py}
to recompute the two outputs and compare them with the reference files.
The command \mbox{\texttt{python3 run.py -{}-example}} checks
Example~\ref{ex:41} separately. Further details are in \texttt{README.txt}.

\section*{Acknowledgment}
OpenAI's ChatGPT assisted in developing and checking the mathematical
arguments, preparing the verification programs and drafting the manuscript.

\end{document}